\documentclass[preprint,12pt]{elsarticle}

\usepackage[utf8]{inputenc}
\usepackage[T1]{fontenc}

\usepackage{amsmath}
\usepackage{amssymb}
\usepackage{amsfonts}
\usepackage{amsthm}
\usepackage{mathtools}

\usepackage{booktabs}
\usepackage{nicefrac}
\usepackage{microtype}
\usepackage{xcolor}
\usepackage{hyperref}
\usepackage{url}

\usepackage{tikz}
\usetikzlibrary{
    arrows.meta,
    positioning,
    decorations.markings
}
\usepackage{subcaption}

\usepackage[disable]{todonotes}

\newcommand{\jm}[1]{}
\newcommand{\bis}[1]{}

\newtheorem{theorem}{Theorem}[section]

\newtheorem{proposition}[theorem]{Proposition}
\newtheorem{corollary}[theorem]{Corollary}
\newtheorem{definition}[theorem]{Definition}

\newtheorem{remark}[theorem]{Remark}

\journal{}

\begin{document}

\begin{frontmatter}

\title{Spectral-Angle Realizability in Topology-Constrained Matrix Families}


\author{Jonas Michel\textsuperscript{\(\dagger\)1,2},
Fearghal O'Donncha\textsuperscript{2}
and Biswajit Basu\textsuperscript{1}}

\address{\textsuperscript{1}School of Engineering,
Trinity College Dublin, Dublin, D02 PN40, Ireland}

\address{\textsuperscript{2}IBM Research,
182 Pearse Street, Dublin, D02 F6N2, Ireland}

\fntext[contact]{\(\dagger\) Corresponding author: \href{mailto:jonas.michel@ibm.com}{jonas.michel@ibm.com}.}

\makeatletter
\def\theaffn{\arabic{affn}}
\makeatother

\begin{abstract}
We investigate the arguments of non-real eigenvalues attainable by real matrices with a prescribed directed graph topology. For a graph $G$, the attainable spectral-angle set $\Theta(G)\subseteq(0,\pi)$ consists of the arguments realized by at least one compatible matrix. We distinguish restrictions imposed by characteristic-polynomial support from those arising through coefficient dependencies. Our main algebraic result characterizes the attainable root arguments for sparse real polynomials $p(\lambda)=\lambda^N+\sum_{j=1}^{m}a_j\lambda^{q_j}+b$ with independently varying real coefficients. If $d=\gcd(q_1,\ldots,q_m)$, the excluded angles are precisely $\{k\pi/d:1\leq k<d,\ d\nmid Nk\}$; hence, full angular realizability holds if and only if $d\mid N$. A coefficient-realization map transfers this characterization to graph-constrained matrix families when the relevant coefficients can be prescribed independently. We obtain exact spectral-angle characterizations for directed cycles, common-anchor edge constructions, and directed bouquets of cycles, together with sharp cycle-deficit thresholds for full realizability in the structured families. Using monotonicity under edge addition, we derive cycle-deficit and edge-count sufficient conditions for more general graphs containing a spanning directed cycle. These results connect the arithmetic of polynomial exponents with directed-cycle structure and coefficient realizability.
\end{abstract}


\end{frontmatter}


\section{Introduction}

The relationship between the zero pattern of a matrix and its possible spectral properties is a central theme in structured inverse eigenvalue problems and qualitative matrix theory. When a matrix pattern is specified by a directed graph, its admissible nonzero entries represent interactions between vertices, while directed cycles describe the feedback structures through which these interactions may influence the spectrum. A fundamental question is therefore which spectral properties are determined by the underlying graph and which can be varied through the choice of admissible matrix entries.

This distinction is particularly relevant to the realization of non-real eigenvalues. In applications involving networked dynamical systems, the interaction topology is often fixed while the strengths of the admissible interactions may vary. Directed feedback structures arise, for example, in biological regulatory networks and synthetic oscillators, including the repressilator \cite{Elowitz2000,Novak2008}, and in recurrent dynamical systems \cite{Jaeger2001}. Structured state-transition matrices also play an important role in modern state-space sequence models \cite{GuDao2024,DaoGu2024}. For a discrete-time linear system $x_{k+1}=Ax_k$, a non-real eigenvalue $\lambda=re^{i\theta}$ corresponds to an oscillatory mode whose angular frequency is determined by $\theta$, while its modulus $r$ determines the growth or decay of that mode. This motivates the question of which spectral directions can be realized by varying the entries of a matrix while preserving its prescribed interaction topology.

In the present work, we formulate this question as a spectral realization problem for directed matrix patterns. Let $G$ be a directed graph and let $\mathcal{A}(G)$ denote the family of real matrices compatible with its edge pattern, where every permitted entry may take an arbitrary real value, including zero. We define the attainable spectral-angle set $\Theta(G)\subseteq(0,\pi)$ as the set of arguments of non-real eigenvalues realized by matrices in $\mathcal{A}(G)$. The central problem is to characterize $\Theta(G)$ in terms of the structure of $G$, and in particular to determine when
\[
    \Theta(G)=(0,\pi).
\]
We refer to this property as \emph{full spectral-angle realizability}. It requires that every angle in the open upper half-plane can be attained by at least one compatible matrix, although the realizing matrix may depend on the prescribed angle. Precise definitions are given in Section~\ref{sec:problem}.

Spectral-angle realizability is related to structured inverse eigenvalue problems and qualitative matrix analysis \cite{Hogben2005,Catral2009,Kim2017,Cavers2026}, but it imposes a fundamentally different realization requirement. Classical inverse eigenvalue problems concern the realization of prescribed spectral data, while spectral arbitrariness requires a matrix pattern to realize every monic real polynomial of the prescribed degree \cite{Drew2000,Kim2017}. In contrast, spectral-angle realizability requires only the existence of one non-real eigenvalue with a prescribed argument; its modulus and the remaining eigenvalues are unrestricted. Thus, full spectral-angle realizability is substantially weaker than spectral arbitrariness and does not amount to arbitrary assignment of the spectrum. As illustrated by Remark~\ref{rem:full_angles_not_spectral_arbitrariness}, a directed graph may admit every spectral angle while failing to be spectrally arbitrary. This separation shows that spectral-angle realizability captures a distinct structural property of directed matrix patterns, motivating its investigation independently of full-spectrum realization.

A basic example illustrates the role of graph topology. For a single directed cycle on $N$ vertices, the characteristic polynomial has the form $\lambda^N-b$, where $b$ is real. Its non-real eigenvalues can therefore attain only the angles $k\pi/N$, with $1\le k<N$. The addition of further directed edges may change this situation substantially. In particular, certain feedback extensions of a directed cycle permit every angle in $(0,\pi)$, despite retaining a highly restricted characteristic-polynomial structure. Thus, the transition from a finite set of attainable directions to full spectral-angle realizability need not require spectral arbitrariness or unrestricted matrix entries. Determining how this transition depends on directed-cycle lengths and their arrangement is a central objective of the paper.

The connection between graph topology and spectral realizability is provided by the combinatorial structure of the characteristic polynomial. Its coefficients can be expressed as weighted sums over vertex-disjoint collections of directed cycles \cite{Torre2007,Cvetkovic1980}. Consequently, the directed-cycle structure determines which powers of the spectral parameter may occur. However, the resulting polynomial support does not, in general, determine the family of characteristic polynomials that can actually be realized. Different coefficients may depend on shared edge weights, producing algebraic dependencies that restrict their simultaneous variation. A characterization based solely on the possible polynomial exponents may therefore overestimate the attainable spectral-angle set. The analysis must distinguish between restrictions imposed by polynomial support and those arising from coefficient realizability.

We address these two mechanisms separately. Our main algebraic result, Theorem~\ref{thm:sparse_angular}, provides an exact characterization of the attainable root arguments for the family of sparse real polynomials
\[
    p(\lambda)=\lambda^N+\sum_{j=1}^{m}a_j\lambda^{q_j}+b,
    \qquad 1\le q_j<N,
\]
where the intermediate exponents are distinct and the real coefficients $a_1,\ldots,a_m,b$ vary independently. Although root-location questions for sparse and lacunary polynomials have been investigated in several settings \cite{Theobald2016,Melman2025,Beaucoup1998}, the present analysis concerns the union of root arguments attainable over a prescribed exponent support under unrestricted real coefficient variation. Writing
\[
    d=\gcd(q_1,\ldots,q_m),
\]
we prove that the excluded angles are precisely
\[
    \left\{
        \frac{k\pi}{d}:
        1\le k<d,\quad d\nmid Nk
    \right\}.
\]
In particular, every angle in $(0,\pi)$ is attainable if and only if $d\mid N$. This result identifies an arithmetic obstruction to angular realizability and provides an exact criterion depending only on the polynomial exponents.

The principal graph-theoretic question is then whether the coefficient freedom required by this algebraic characterization is available within a prescribed matrix pattern. To address this, we introduce a coefficient-realization map from admissible edge weights to the coefficients of the associated characteristic polynomial. Surjectivity of this map provides a sufficient condition for transferring the sparse-polynomial characterization to the corresponding graph-constrained matrix family. This separates the spectral-angle problem into two components: identifying the polynomial support permitted by the directed-cycle structure and determining whether the associated coefficients can be prescribed independently.

We apply this framework to structured families of directed graphs for which the coefficient-realization problem can be resolved explicitly. For directed cycles with additional edges directed towards a common anchor vertex, and for directed bouquets of cycles sharing a single vertex, we establish exact characterizations of the attainable spectral-angle sets. In both families, the result is governed by divisibility relations involving differences between directed-cycle lengths. These characterizations show that the attainable directions can be determined from a small collection of arithmetic invariants of the graph, without prescribing the complete spectrum of a compatible matrix.

Beyond these exact classifications, we obtain an extremal consequence of the cycle-length characterization. For the common-anchor and bouquet families, we derive a sharp threshold on the number of distinct cycle-length deficits that guarantees full spectral-angle realizability independently of the particular deficit values. We then use monotonicity under the addition of admissible edges to extend the analysis to more general directed graphs containing a spanning directed cycle. This yields sufficient conditions based on cycle-length deficits and on the number of additional edges. Unlike the exact results for the structured families, these conditions do not require an explicit characterization of the full coefficient-realization map of the larger graph.

The main contributions of this paper are threefold. First, Theorem~\ref{thm:sparse_angular} establishes an exact arithmetic characterization of the attainable root arguments for sparse real polynomials with independently varying coefficients, identifying the excluded angles and a necessary and sufficient condition for full angular realizability. Second, we introduce a coefficient-realization framework and obtain exact characterizations of the attainable spectral-angle sets for common-anchor constructions and directed bouquets of cycles (Theorems~\ref{thm:common_anchor_chords} and~\ref{thm:directed_bouquets}). Third, we establish a sharp threshold on the number of distinct cycle deficits for these structured families and derive sufficient conditions for full spectral-angle realizability in more general directed graphs containing a spanning directed cycle. Together, these results connect polynomial exponent arithmetic, directed-cycle topology, and attainable spectral directions.

The analysis concerns existence under arbitrary real edge weights, including zero, and does not impose stability, sign restrictions, or simultaneous realization of multiple prescribed angles. These assumptions isolate the constraints arising from the prescribed zero pattern before additional spectral or dynamical requirements are introduced. The resulting characterization is therefore a structural statement about admissible matrix spectra rather than a stability or frequency-design criterion for a particular weighted system.

The paper is organized as follows. Section~\ref{sec:problem} introduces the spectral-angle realization problem and establishes its basic structural properties. Section~\ref{sec:3} develops the sparse-polynomial characterization and the coefficient-realization framework. Section~\ref{sec:exact} derives exact results for directed cycles, common-anchor constructions, and directed bouquets, together with their arithmetic and extremal consequences. Section~\ref{sec:5} establishes sufficient conditions for more general directed graphs. Section~\ref{sec:6} concludes with limitations and directions for further investigation.
\section{Problem Formulation and Structural Properties}
\label{sec:problem}

We first define the topology-compatible matrix family and the attainable spectral-angle set.
We then establish structural properties that will be used in the subsequent analysis.

\subsection{Matrix Families and Spectral-Angle Realizability}
\label{sec:attainable_angles}

Let $G=(V,E)$ be a directed graph with vertex set $V=\{1,\ldots,N\}$.
An edge $j\to i$ represents an admissible directed interaction from vertex $j$ to vertex $i$.
We associate with $G$ the matrix family
$$
    \mathcal{A}(G)
    =
    \left\{
        A\in\mathbb{R}^{N\times N}:
        A_{ij}=0
        \text{ whenever }(j\to i)\notin E
    \right\}.
$$
All permitted entries may take arbitrary real values, including zero.
Consequently, the support of an individual matrix in $\mathcal{A}(G)$ may be a strict subgraph of $G$.
Diagonal entries follow the same convention, so $A_{ii}$ may be nonzero only if the self-loop $i\to i$ belongs to $E$.
A graph without self-loops will be called \emph{loopless}.

For a matrix $A$, let $\sigma(A)$ denote its spectrum.
Every non-real eigenvalue in the upper half-plane can be written as
$$
    \lambda=re^{i\theta},
    \qquad
    r>0,
    \qquad
    \theta\in(0,\pi).
$$
We call $\theta=\arg(\lambda)$ the \emph{spectral angle} of $\lambda$.
Since $A$ is real, its non-real eigenvalues occur in complex-conjugate pairs, so it is sufficient to consider the upper half-plane.

The matrix family $\mathcal{A}(G)$ is closed under multiplication by positive scalars.
In particular, if $re^{i\theta}\in\sigma(A)$ for some $A\in\mathcal{A}(G)$ and $r>0$, then
$$
    e^{i\theta}
    \in
    \sigma\left(\frac{1}{r}A\right),
    \qquad
    \frac{1}{r}A\in\mathcal{A}(G).
$$
Thus, angular realizability is independent of the eigenvalue modulus.

\begin{definition}[Attainable spectral-angle set]
\label{def:attainable_angles}
For a directed graph $G$, the \emph{attainable spectral-angle set} is
$$
    \Theta(G)
    =
    \left\{
        \theta\in(0,\pi):
        \exists A\in\mathcal{A}(G)
        \text{ such that }
        e^{i\theta}\in\sigma(A)
    \right\}.
$$
\end{definition}

The spectral-angle realizability problem is to determine whether a prescribed angle $\theta\in(0,\pi)$ belongs to $\Theta(G)$.
More generally, we seek to characterize $\Theta(G)$ from structural properties of $G$.
Of particular interest are the cases
$$
    \Theta(G)=\varnothing
    \qquad\text{and}\qquad
    \Theta(G)=(0,\pi),
$$
corresponding respectively to the absence of non-real spectral angles and to \emph{full spectral-angle realizability}.
The latter property permits the realizing matrix to depend on the target angle and does not require several prescribed angles to occur simultaneously in a single spectrum.

\subsection{Structural Properties}
\label{sec:structural}

The attainable spectral-angle set satisfies several structural properties that reduce the class of directed graphs that must be considered.
We establish monotonicity under edge addition, characterize the acyclic case, and show that the attainable spectral-angle set decomposes over the strongly connected components of the graph.
These properties will also be used to derive sufficient conditions for full spectral-angle realizability.

\subsubsection{Monotonicity Under Edge Addition}

We first show that adding admissible interactions cannot remove attainable spectral angles.

\begin{proposition}[Monotonicity under edge addition]
\label{prop:monotonicity}
Let $G=(V,E_G)$ and $H=(V,E_H)$ be directed graphs on the same vertex set.
If
$$
    E_G\subseteq E_H,
$$
then
$$
    \Theta(G)\subseteq\Theta(H).
$$
\end{proposition}

\begin{proof}
Since $E_G\subseteq E_H$, every matrix compatible with $G$ is also compatible with $H$.
Therefore,
$$
    \mathcal{A}(G)\subseteq\mathcal{A}(H).
$$
It follows directly that
$$
    \Theta(G)\subseteq\Theta(H).
$$
\end{proof}

Proposition~\ref{prop:monotonicity} shows that enlarging the set of admissible edges can only preserve or enlarge the attainable spectral-angle set.
This property will be particularly useful when exactly characterized subgraphs are used to obtain sufficient conditions for more general topologies.

\subsubsection{Acyclic Topologies}

For the real matrix family $\mathcal{A}(G)$, the absence of directed cycles provides an immediate obstruction to non-real eigenvalues.

\begin{proposition}[Acyclic graphs]
\label{prop:acyclic}
If $G$ is a directed acyclic graph, then
$$
    \Theta(G)=\varnothing.
$$
\end{proposition}

\begin{proof}
Since $G$ is acyclic, its vertices admit a topological ordering.
With respect to this ordering, every matrix $A\in\mathcal{A}(G)$ is triangular and therefore has only real eigenvalues.
Hence, $\Theta(G)=\varnothing$.
\end{proof}

Thus, the presence of a directed cycle is necessary for a nonempty attainable spectral-angle set.

\subsubsection{Strongly Connected Components}

The attainable spectral angles of a general directed graph are completely determined by its strongly connected components.

\begin{proposition}[Strongly connected component decomposition]
\label{prop:scc}
Let $C_1,\ldots,C_m$ denote the strongly connected components of a directed graph $G$.
Then
$$
    \Theta(G)
    =
    \bigcup_{k=1}^{m}\Theta(C_k).
$$
\end{proposition}

\begin{proof}
After topologically ordering the strongly connected components and simultaneously permuting rows and columns, every matrix $A\in\mathcal{A}(G)$ has block triangular form, with diagonal blocks $A_k\in\mathcal{A}(C_k)$.
Hence,
$$
    \sigma(A)
    =
    \bigcup_{k=1}^{m}\sigma(A_k),
$$
which implies
$$
    \Theta(G)
    \subseteq
    \bigcup_{k=1}^{m}\Theta(C_k).
$$

Conversely, any matrix in $\mathcal{A}(C_k)$ can be embedded as the corresponding diagonal block of a matrix in $\mathcal{A}(G)$, with all remaining admissible entries chosen equal to zero.
Thus, $\Theta(C_k)\subseteq\Theta(G)$ for every $k$, which gives the reverse inclusion.
\end{proof}

Proposition~\ref{prop:scc} reduces the characterization of attainable spectral angles for an arbitrary directed graph to the corresponding problem on its strongly connected components.
Accordingly, the subsequent exact analysis focuses primarily on strongly connected topologies.

\section{Algebraic Framework for Spectral-Angle Realizability}\label{sec:3}

\subsection{Characteristic Polynomials of Weighted Digraphs}
\label{sec:characteristic_polynomials}

Let $G$ be a weighted digraph on $N$ vertices with weighted adjacency matrix $A$.
Its characteristic polynomial is
$$
    p_G(\lambda)
    =
    \det(\lambda I-A)
    =
    \lambda^N
    +a_1\lambda^{N-1}
    +\cdots
    +a_{N-1}\lambda
    +a_N.
$$

The coefficients of $p_G(\lambda)$ admit a combinatorial interpretation in terms of the directed cycles of $G$. We recall the following coefficient theorem for weighted digraphs.

\begin{theorem}[Coefficient theorem for weighted digraphs
{\cite[Theorem~1.2]{Cvetkovic1980};
see also \cite[Eq.~(5)]{Torre2007}}]
\label{thm:coefficient_digraphs}
For $j=1,\ldots,N$,
\begin{equation}
    a_j
    =
    \sum_{L\in\mathcal{L}_j}
    (-1)^{n(L)}\Pi(L),
\end{equation}
where $\mathcal{L}_j$ denotes the set of all linear subdigraphs of $G$ containing exactly $j$ vertices. A linear subdigraph is a vertex-disjoint union of directed cycles, $n(L)$ denotes the number of directed cycles in $L$, and $\Pi(L)$ denotes the product of the weights of all arcs belonging to $L$.
\end{theorem}

An immediate consequence is that the topology of $G$ constrains the support of its characteristic polynomial.
In particular, if $G$ contains no linear subdigraph on exactly $j$ vertices, then
$$
    \mathcal{L}_j=\varnothing
    \qquad\Longrightarrow\qquad
    a_j=0.
$$
Thus, a coefficient $a_j$ can be nonzero only if $G$ contains a collection of vertex-disjoint directed cycles whose total number of vertices is $j$.

The coefficient theorem therefore provides the first link between graph topology and spectral-angle realizability: the directed-cycle structure of $G$ determines which powers of $\lambda$ may occur in its characteristic polynomial.
This motivates the sparse-polynomial problem studied in the next subsection, where we first characterize angular realizability for a prescribed polynomial support independently of the graph that generates it.

\subsection{Angular Realizability of Sparse Polynomials}
\label{sec:sparse_angular}

Sparse and lacunary polynomials have been studied extensively from the viewpoint of complex root location.
Classical and modern results include bounds on root moduli and zero-free sectors induced by restrictions on the coefficients and gaps in the exponent support \cite{Theobald2016,Melman2025}.
Related work has also examined the existence of roots on prescribed rays for power series with restricted coefficients \cite{Beaucoup1998}.
Here, we fix the exponent support but allow all corresponding real coefficients to vary independently and without magnitude or sign restrictions.
Our objective is to characterize exactly the union of root arguments attainable across this polynomial family, rather than to locate the roots of a fixed polynomial or optimize their moduli under coefficient constraints.

Consider the family of real sparse polynomials
$$
    p(\lambda)
    =
    \lambda^N
    +
    \sum_{j=1}^{m} a_j\lambda^{q_j}
    +
    b,
$$
where
$$
    1\le q_j<N,
    \qquad
    a_j,b\in\mathbb{R},
    \qquad
    j=1,\ldots,m,
$$
and the exponents $q_1,\ldots,q_m$ are distinct.

As established in Subsection~\ref{sec:attainable_angles}, spectral-angle realizability is invariant under positive scaling, so it is sufficient to consider eigenvalues on the upper unit semicircle.
Since $\lambda$ is an eigenvalue precisely when it is a root of the corresponding characteristic polynomial, we define
$$
    \Theta_{N;q_1,\ldots,q_m}
    =
    \left\{
        \theta\in(0,\pi):
        \exists\,a_1,\ldots,a_m,b\in\mathbb{R}
        \text{ such that }
        p(e^{i\theta})=0
    \right\}.
$$

Thus, $\Theta_{N;q_1,\ldots,q_m}$ records the spectral angles attainable by polynomials with the prescribed exponent pattern $N,q_1,\ldots,q_m,0$, while the corresponding real coefficients vary freely.
We now prove the following theorem, which provides an exact characterization of this set.
\begin{theorem}[Sparse-polynomial angular realizability]
\label{thm:sparse_angular}
Let
$$
    d=\gcd(q_1,\ldots,q_m).
$$
Then
\begin{equation}
    \boxed{
    \Theta_{N;q_1,\ldots,q_m}
    =
    (0,\pi)
    \setminus
    \left\{
        \frac{k\pi}{d}:
        1\le k<d,\;
        d\nmid Nk
    \right\}.
    }
    \label{eq:sparse_angle_characterization}
\end{equation}
In particular,
$$
    \boxed{
    \Theta_{N;q_1,\ldots,q_m}
    =
    (0,\pi)
    \quad\Longleftrightarrow\quad
    d\mid N.
    }
$$
\end{theorem}

\begin{proof}
Fix $\theta\in(0,\pi)$.
By the preceding normalization, it is sufficient to determine whether the coefficients $a_1,\ldots,a_m,b\in\mathbb{R}$ can be chosen so that
\begin{equation}
    e^{iN\theta}
    +
    \sum_{j=1}^{m}a_j e^{iq_j\theta}
    +
    b
    =
    0.
    \label{eq:sparse_unit_root_condition}
\end{equation}

Using Euler's formula,
$
    e^{is\theta}
    =
    \cos(s\theta)
    +
    i\sin(s\theta),
$
the imaginary part of \eqref{eq:sparse_unit_root_condition} is
\begin{equation}
    \sin(N\theta)
    +
    \sum_{j=1}^{m}a_j\sin(q_j\theta)
    =
    0.
    \label{eq:sparse_imaginary}
\end{equation}

Since $b\in\mathbb{R}$ is freely chosen, once \eqref{eq:sparse_imaginary} is satisfied we may set
$$
    b
    =
    -\operatorname{Re}\left(
        e^{iN\theta}
        +
        \sum_{j=1}^{m}a_j e^{iq_j\theta}
    \right),
$$
which cancels the remaining real part.
Hence, angular realizability is determined by whether the coefficients $a_1,\ldots,a_m$ can be chosen to satisfy \eqref{eq:sparse_imaginary}.

We now determine when \eqref{eq:sparse_imaginary} can be satisfied.
Choose an index $j_0\in\{1,\ldots,m\}$ and set $a_j=0$ for $j\neq j_0$.
Then \eqref{eq:sparse_imaginary} reduces to
$$
    \sin(N\theta)
    +
    a_{j_0}\sin(q_{j_0}\theta)
    =
    0.
$$
Provided that $\sin(q_{j_0}\theta)\neq0$, the equation is solved by
$$
    a_{j_0}
    =
    -\frac{\sin(N\theta)}
    {\sin(q_{j_0}\theta)},
    \qquad
    \sin(q_{j_0}\theta)\neq0.
$$
Hence, if there exists at least one index $j_0\in\{1,\ldots,m\}$ such that $\sin(q_{j_0}\theta)\neq0,$ then the imaginary part can be made to vanish, and the remaining real part can be canceled by an appropriate choice of $b$.

Therefore, the only angles that require further consideration are those for which all coefficients of $a_1,\ldots,a_m$ in \eqref{eq:sparse_imaginary} vanish simultaneously, that is,
$$
    \sin(q_j\theta)=0,
    \qquad
    j=1,\ldots,m.
$$

Equivalently,
$$
    q_j\theta\in\pi\mathbb{Z},
    \qquad
    j=1,\ldots,m.
$$

Let
$$
    d=\gcd(q_1,\ldots,q_m).
$$

By B\'ezout's identity, there exist integers $c_1,\ldots,c_m$ such that
$$
    d=\sum_{j=1}^{m}c_jq_j.
$$
Since $q_j\theta\in\pi\mathbb{Z}$ for every $j$, and $c_j\in\mathbb{Z}$, it follows that
$$
    d\theta
    =
    \sum_{j=1}^{m}c_jq_j\theta
    \in
    \pi\mathbb{Z}.
$$
Thus, there exists $k\in\mathbb{Z}$ such that $d\theta=k\pi$, so $\theta=k\pi/d$.
Since $\theta\in(0,\pi)$, it follows that $1\le k<d$.

Conversely, suppose that
$$
    \theta=\frac{k\pi}{d},
    \qquad
    1\le k<d.
$$
Since \(d=\gcd(q_1,\ldots,q_m)\), we have \(d\mid q_j\) for every \(j\).
Hence,
$$
    q_j\theta
    =
    \frac{q_j}{d}k\pi
    \in
    \pi\mathbb{Z},
$$
and therefore
$$
    \sin(q_j\theta)=0,
    \qquad
    j=1,\ldots,m.
$$

Thus,
$$
    \sin(q_j\theta)=0
    \text{ for all }j
    \quad\Longleftrightarrow\quad
    \theta=\frac{k\pi}{d},
    \qquad
    1\le k<d.
$$

It remains to determine which of these candidate angles are attainable.
For $\theta=k\pi/d$, all terms involving $a_1,\ldots,a_m$ vanish from the imaginary-part condition \eqref{eq:sparse_imaginary}, which therefore reduces to
$$
    \sin(N\theta)=0.
$$
Substituting $\theta=k\pi/d$ gives
$$
    \sin\left(\frac{Nk\pi}{d}\right)=0,
$$
which holds if and only if
$$
    d\mid Nk.
$$
If $d\mid Nk$, the imaginary part vanishes and the remaining real part can be canceled by an appropriate choice of $b$, so the angle is attainable.
If $d\nmid Nk$, the imaginary part cannot vanish, and the angle is excluded.

Hence, among the candidate angles $\theta=k\pi/d$, precisely those satisfying $d\nmid Nk$ are excluded.
Therefore,
$$
    \Theta_{N;q_1,\ldots,q_m}
    =
    (0,\pi)
    \setminus
    \left\{
        \frac{k\pi}{d}:
        1\le k<d,\;
        d\nmid Nk
    \right\},
$$
which proves \eqref{eq:sparse_angle_characterization}.

Finally, if $d\mid N$, then $d\mid Nk$ for every $k$, so the exceptional set is empty.
Conversely, if $d\nmid N$, then $d>1$, and taking $k=1$ gives the excluded angle $\pi/d$.
Hence,
$$
    \Theta_{N;q_1,\ldots,q_m}
    =
    (0,\pi)
    \quad\Longleftrightarrow\quad
    d\mid N.
$$
\end{proof}

The exceptional set in Theorem~\ref{thm:sparse_angular}
yields the following two corollaries.

\begin{corollary}[Number of excluded angles]
\label{cor:sparse_count}
Let
$$
    g=\gcd(N,d).
$$
Then the number of excluded angles is
$$
    d-g.
$$
\end{corollary}

\begin{proof}
Consider
$$
    N=gN',
    \qquad
    d=gd',
    \qquad
    \gcd(N',d')=1.
$$

By Theorem~\ref{thm:sparse_angular}, a candidate angle
$$
    \theta=\frac{k\pi}{d},
    \qquad
    1\le k<d,
$$
is attainable precisely when
$$
    d\mid Nk.
$$
Using \(N=gN'\) and \(d=gd'\), this condition is equivalent to
$$
    gd'\mid gN'k,
$$
and therefore to
$$
    d'\mid N'k.
$$
Since \(\gcd(N',d')=1\), Euclid's lemma implies
$$
    d'\mid k.
$$

Hence, among the candidate values \(k=1,\ldots,d-1\), an angle is attainable precisely when \(k\) is a positive multiple of \(d'\).
Since \(d=gd'\), writing \(k=rd'\) gives \(1\leq r<g\), so there are exactly \(g-1\) possible integer values of \(r\).
Thus, of the \(d-1\) candidate angles, \(g-1\) are attainable.
Consequently, the number of excluded angles is
$$
    \underbrace{(d-1)}_{\text{candidate angles}}
    -
    \underbrace{(g-1)}_{\text{attainable candidate angles}}
    =
    d-g.
$$
\end{proof}

A particularly useful special case occurs when the intermediate exponents are coprime.

\begin{corollary}[Coprime intermediate exponents]
\label{cor:coprime_exponents}
If
$$
    \gcd(q_1,\ldots,q_m)=1,
$$
then
$$
    \Theta_{N;q_1,\ldots,q_m}
    =
    (0,\pi).
$$
\end{corollary}

\begin{proof}
In this case \(d=\gcd(q_1,\ldots,q_m)=1\), so \(d\mid N\).
The conclusion follows directly from Theorem~\ref{thm:sparse_angular}.
\end{proof}

Theorem~\ref{thm:sparse_angular} relies essentially on the fact that the coefficients $a_1,\ldots,a_m,b$ can be prescribed independently over $\mathbb{R}$.
For characteristic polynomials arising from graph-compatible matrices, the coefficient theorem determines which monomials may occur, but it does not guarantee this coefficient freedom.
The same edge weights may contribute to several cycle products and thereby create algebraic dependencies between different coefficients.
Applying Theorem~\ref{thm:sparse_angular} to a particular graph therefore requires a separate analysis of which coefficient tuples can actually be realized.

\subsection{Coefficient Realizability for Graphs}
\label{sec:coefficient_realizability}

To formalize this coefficient-realizability problem, let \(G=(V,E)\) be a directed graph on \(N\) vertices, and let \(w\in\mathbb{R}^{|E|}\) denote the vector of real edge weights.
Let \(A(w)\) denote the corresponding weighted adjacency matrix.

Suppose that the topology of $G$, through the coefficient theorem, restricts its characteristic polynomial to the form
\begin{equation}
    p_G(\lambda;w)
    =
    \lambda^N
    +
    \sum_{j=1}^{m}\alpha_j(w)\lambda^{q_j}
    +
    \beta(w),
    \label{eq:graph_sparse_polynomial}
\end{equation}
where the exponents $q_1,\ldots,q_m$ are distinct and satisfy
$$
    1\le q_j<N,
    \qquad
    j=1,\ldots,m.
$$
The coefficient functions
$$
    \alpha_1,\ldots,\alpha_m,\beta:
    \mathbb{R}^{|E|}\longrightarrow\mathbb{R}
$$
are polynomial functions of the edge weights determined by the linear subdigraphs appearing in Theorem~\ref{thm:coefficient_digraphs}.

\begin{definition}[Coefficient-realization map]
\label{def:coefficient_realization_map}
Define
$$
    \Phi_G:
    \mathbb{R}^{|E|}
    \longrightarrow
    \mathbb{R}^{m+1}
$$
by
$$
    \Phi_G(w)
    =
    \bigl(
        \alpha_1(w),\ldots,\alpha_m(w),\beta(w)
    \bigr).
$$
\end{definition}

Maps from admissible matrix entries to characteristic-polynomial coefficients also arise in the theory of spectrally arbitrary matrix patterns. 
In that setting, spectral arbitrariness requires realization of every monic real polynomial of the appropriate degree, and coefficient maps together with Jacobian-based methods have been used to establish sufficient coefficient freedom \cite{Kim2017, Drew2000,Bergsma2012}. 
The map $\Phi_G$ introduced here serves a more restricted purpose: rather than requiring arbitrary realization of the complete characteristic polynomial, it retains only the coefficients associated with the sparse support induced by the graph and determines whether those coefficients can be prescribed freely.

The set
$$
    \Phi_G(\mathbb{R}^{|E|})
    \subseteq
    \mathbb{R}^{m+1}
$$
therefore consists precisely of the coefficient tuples realizable by
matrices compatible with $G$.
In particular,
$$
    \Phi_G(\mathbb{R}^{|E|})
    =
    \mathbb{R}^{m+1}
$$
means that every coefficient tuple in $\mathbb{R}^{m+1}$ can be realized.
Equivalently, the coefficient-realization map $\Phi_G$ is surjective.
In this sense, the coefficients
$\alpha_1(w),\ldots,\alpha_m(w),\beta(w)$ can be prescribed independently over
$\mathbb{R}$.

The following result transfers the sparse-polynomial characterization to a graph whenever this coefficient freedom is available.

\begin{theorem}[Coefficient-realization transfer]
\label{thm:coefficient_realization_transfer}
Let $G$ be a directed graph on $N$ vertices whose characteristic polynomials have the form \eqref{eq:graph_sparse_polynomial}.
If
$$
    \Phi_G(\mathbb{R}^{|E|})
    =
    \mathbb{R}^{m+1},
$$
then
$$
    \Theta(G)
    =
    \Theta_{N;q_1,\ldots,q_m}.
$$
\end{theorem}

\begin{proof}
Surjectivity of $\Phi_G$ implies that for every coefficient tuple
$$
    (a_1,\ldots,a_m,b)
    \in
    \mathbb{R}^{m+1},
$$
there exists a choice of edge weights $w\in\mathbb{R}^{|E|}$ such that
$$
    \alpha_j(w)=a_j,
    \qquad
    j=1,\ldots,m,
    \qquad
    \beta(w)=b.
$$
Hence the characteristic polynomials realizable by matrices compatible with $G$ are exactly the sparse polynomials
$$
    \lambda^N
    +
    \sum_{j=1}^{m}a_j\lambda^{q_j}
    +
    b,
    \qquad
    a_j,b\in\mathbb{R}.
$$
Therefore,
$$
    \Theta(G)
    =
    \Theta_{N;q_1,\ldots,q_m}.
$$
\end{proof}

Combining Theorem~\ref{thm:coefficient_realization_transfer} with
Theorem~\ref{thm:sparse_angular} gives an exact characterization of
$\Theta(G)$ whenever $\Phi_G$ is surjective.
In particular, if
$$
    d=\gcd(q_1,\ldots,q_m),
$$
then, under the surjectivity assumption,
$$
    \Theta(G)=(0,\pi)
    \quad\Longleftrightarrow\quad
    d\mid N.
$$

Thus, the analysis of a particular graph family separates into two steps: first determine the exponent pattern of its characteristic polynomials from the directed-cycle structure, and then determine whether the associated coefficient-realization map is surjective.

\section{Exact Results for Structured Directed Graphs}
\label{sec:exact}

\begin{figure}[htbp]
\centering

\begin{subfigure}[c]{0.32\textwidth}
\centering
\resizebox{!}{3.1cm}{%
\begin{tikzpicture}[
    >=Stealth,
    vertex/.style={
        circle, draw, minimum size=6mm,
        inner sep=0pt
    },
    edge/.style={->, thick},
    every node/.style={font=\small}
]
    \node[vertex] (1) at (90:1.6) {$1$};
    \node[vertex] (2) at (18:1.6) {$2$};
    \node[vertex] (3) at (-54:1.6) {$3$};
    \node (dots) at (-126:1.6) {$\cdots$};
    \node[vertex] (N) at (162:1.6) {$N$};

    \draw[edge] (1) --
        node[above right] {$w_1$} (2);
    \draw[edge] (2) --
        node[right] {$w_2$} (3);
    \draw[edge] (3) -- (dots);
    \draw[edge] (dots) --
        node[below left] {$w_{N-1}$} (N);
    \draw[edge] (N) --
        node[above left] {$w_N$} (1);

\end{tikzpicture}%
}
\caption{Directed cycle $C_N$.}
\label{fig:directed_cycle}
\end{subfigure}%
\hfill
\begin{subfigure}[c]{0.32\textwidth}
\centering
\resizebox{!}{3.1cm}{%
\begin{tikzpicture}[
    >=Stealth,
    vertex/.style={
        circle, draw, minimum size=6mm,
        inner sep=0pt, fill=white
    },
    edge/.style={
        ->, thick, shorten >=2pt, shorten <=2pt
    },
    chord/.style={
        ->, thick, dashed, blue,
        shorten >=2pt, shorten <=2pt
    },
    every node/.style={font=\small}
]
    \node[vertex] (v1) at (90:1.6) {$1$};
    \node[vertex] (v2) at (18:1.6) {$2$};
    \node[vertex] (vl1) at (-40:1.6) {$\ell_1$};
    \node (dots) at (-90:1.6) {$\cdots$};
    \node[vertex] (vlm) at (-140:1.6) {$\ell_m$};
    \node[vertex] (vN) at (162:1.6) {$N$};

    \draw[edge] (v1) -- (v2);
    \draw[edge] (v2) -- (vl1);
    \draw[edge] (vl1) -- (dots);
    \draw[edge] (dots) -- (vlm);
    \draw[edge] (vlm) -- (vN);
    \draw[edge] (vN) -- (v1);

    \draw[chord]
        (vl1) to[bend left=10]
        node[right, pos=0.5] {$c_1$} (v1.300);

    \draw[chord]
        (vlm) to[bend right=10]
        node[left, pos=0.5] {$c_m$} (v1.240);

\end{tikzpicture}%
}
\caption{Common-anchor chords.}
\label{fig:common_anchor_chords}
\end{subfigure}%
\hfill
\begin{subfigure}[c]{0.32\textwidth}
\centering
\resizebox{!}{3.1cm}{%
\begin{tikzpicture}[
    >=Stealth,
    vertex/.style={
        circle, draw, minimum size=6mm,
        inner sep=0pt, fill=white
    },
    cycle/.style={
        <-, thick, dashed, >={Stealth}
    },
    every node/.style={font=\small}
]

    \node[vertex] (v) at (0,0) {$v$};

    \draw[cycle]
        (v.135)
        .. controls (-0.65,1.9) and (-2.2,2.1) ..
        (-2.2,1.0)
        .. controls (-2.2,0.15) and (-0.65,0.35) ..
        (v.135);
    \node at (-1.35,1.05) {$C_1$};

    \draw[cycle]
        (v.45)
        .. controls (0.65,0.35) and (2.2,0.15) ..
        (2.2,1.0)
        .. controls (2.2,2.1) and (0.65,1.9) ..
        (v.45);
    \node at (1.35,1.05) {$C_2$};

    \draw[cycle]
        (v.225)
        .. controls (-0.65,-0.35) and (-2.2,-0.15) ..
        (-2.2,-1.0)
        .. controls (-2.2,-2.1) and (-0.65,-1.9) ..
        (v.225);
    \node at (-1.35,-1.05) {$C_m$};

    \draw[cycle]
        (v.315)
        .. controls (0.65,-1.9) and (2.2,-2.1) ..
        (2.2,-1.0)
        .. controls (2.2,-0.15) and (0.65,-0.35) ..
        (v.315);
    \node at (1.35,-1.05) {$\cdots$};

    \node[vertex] at (0,0) {$v$};

\end{tikzpicture}%
}
\caption{Directed bouquet (schematic).}
\label{fig:directed_bouquet}
\end{subfigure}

\caption{Three structured families of directed graphs:
(a) a directed cycle $C_N$;
(b) a spanning directed cycle with chords
$\ell_i\to1$ directed towards a common anchor vertex;
(c) a directed bouquet of cycles
$C_1,\ldots,C_m$ sharing exactly one vertex $v$
and otherwise vertex-disjoint.}
\label{fig:structured_families}

\end{figure}
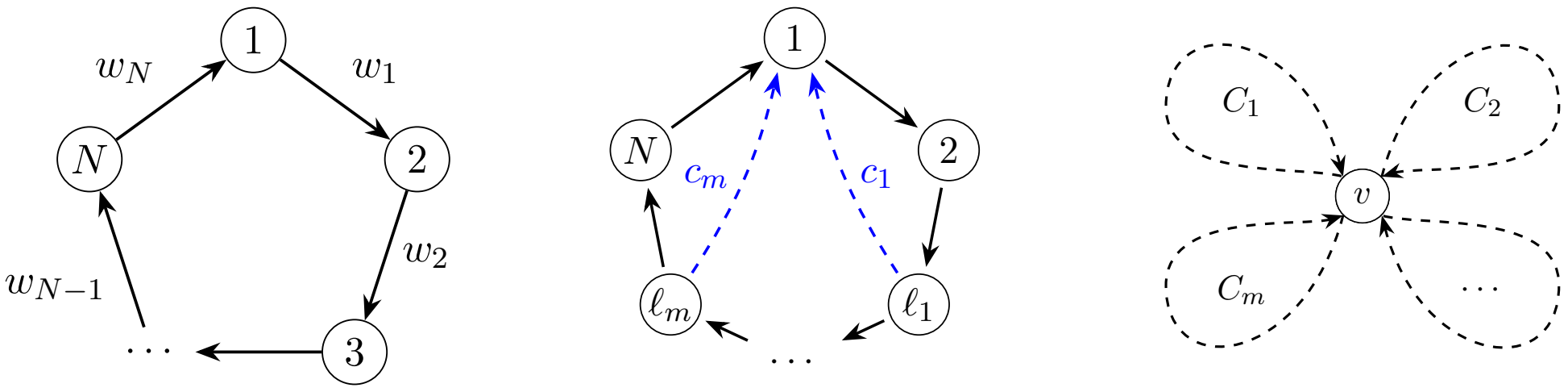

We now derive exact spectral-angle characterizations for three structured families of directed graphs, illustrated in Figure~\ref{fig:structured_families}.
These families represent elementary feedback architectures in directed interaction networks: a single closed interaction loop, a loop augmented by additional feedback connections, and multiple feedback loops sharing a common component.
They range from directed cycles, which admit only finitely many spectral angles, to common-anchor constructions and directed bouquets, which can achieve full spectral-angle realizability.
In the latter two families, self-loops at the common vertex are permitted and are treated as directed cycles of length one.
In each case, the cycle structure yields a sparse characteristic polynomial whose relevant coefficients can be prescribed independently through the edge weights, allowing the results of the preceding section to be applied.

\subsection{Directed Cycles}
\label{sec:directed_cycles}

We begin with the simplest strongly connected topology, a directed cycle (as shown in Figure~\ref{fig:directed_cycle}).
Let $C_N$ denote
$$
1\to2\to\cdots\to N\to1,
$$
with real edge weights $w_1,\ldots,w_N$.

For $j<N$, the graph $C_N$ contains no linear subdigraph on exactly
$j$ vertices, while the unique linear subdigraph on $N$ vertices is
the cycle itself. Hence, by Theorem~\ref{thm:coefficient_digraphs},
\begin{equation}
    p_A(\lambda)=\lambda^N-W,
    \qquad
    W=\prod_{j=1}^{N}w_j.
    \label{eq:cycle_char_poly}
\end{equation}
Moreover, $W$ can take any value in $\mathbb{R}$: setting
$w_1=\cdots=w_{N-1}=1$ and $w_N=W$ realizes any prescribed cycle
product.

We now determine the attainable spectral angles. If $W=0$, then the
only eigenvalue is $\lambda=0$, which contributes no spectral angle.
Suppose therefore that $W\neq0$, and write
$\lambda=re^{i\theta}$ with $r>0$. By
\eqref{eq:cycle_char_poly}, $\lambda^N=W\in\mathbb{R}$, so
$$
r^N e^{iN\theta}\in\mathbb{R}.
$$
Since $W\in\mathbb{R}$, the imaginary part of $r^N e^{iN\theta}$ must
vanish. Hence $\sin(N\theta)=0$, and therefore
$$
N \theta={m\pi},
\qquad 
\theta=\frac{m\pi}{N},
\qquad
m\in\mathbb{Z}.
$$
Restricting to the upper half-plane, where $\theta\in(0,\pi)$, gives
$$
\theta=\frac{m\pi}{N},
\qquad
m=1,\ldots,N-1.
$$

Conversely, each such angle is attainable. For any
$m\in\{1,\ldots,N-1\}$, choose $W=(-1)^m$, which is possible since
$W$ may be any real number. Then $\lambda=e^{im\pi/N}$ satisfies
$$
\lambda^N=e^{im\pi}=(-1)^m=W,
$$
so $\lambda$ is an eigenvalue of the corresponding weighted cycle and
has spectral angle $m\pi/N$.

We therefore obtain the following exact characterization.

\begin{proposition}[Directed cycle]
\label{prop:directed_cycle}
For a directed cycle $C_N$,
$$
\boxed{
\Theta(C_N)
=
\left\{
    \frac{m\pi}{N}:
    m=1,\ldots,N-1
\right\}.
}
$$
\end{proposition}

\subsection{Directed Cycles with Common-Anchor Edges}
\label{sec:common_anchor_chords}

Section~\ref{sec:directed_cycles} shows that a single directed cycle admits only a finite set of spectral angles.
We now examine how this changes when additional directed edges are introduced.
We consider a structured family in which all added edges are directed towards a common vertex of the spanning directed cycle (Figure~\ref{fig:common_anchor_chords}).
After a cyclic relabelling of the vertices, this vertex may be taken to be vertex $1$.
The added edges can then be written as $\ell_i\to1$, where $\ell_i=1$ corresponds to a self-loop at the common vertex.
This construction ensures that each additional edge creates exactly one additional directed cycle, that every directed cycle contains vertex $1$, and that no directed cycle contains more than one additional edge.

Let $G$ be obtained from the directed cycle
$$
    C_N:
    \qquad
    1\to2\to\cdots\to N\to1,
$$
with real edge weights $w_1,\ldots,w_N$, by adding $m\ge1$ directed edges
$$
    \ell_i\to1,
    \qquad
    1\le\ell_1<\cdots<\ell_m<N,
$$
with respective real weights $c_1,\ldots,c_m$.
In particular, the construction admits a self-loop at the common vertex.

Each additional edge $\ell_i\to1$ closes the directed path $1\to2\to\cdots\to\ell_i$ and therefore creates a directed cycle $C_{\ell_i}$ of length $\ell_i$.
For $\ell_i=1$, this cycle consists of the self-loop at vertex $1$.
Hence all additional cycles share the common vertex $1$, and the directed cycles of $G$ are
$$
    C_{\ell_1},\ldots,C_{\ell_m},C_N.
$$

Denote their cycle products by
$$
    W_N=\prod_{j=1}^{N}w_j,
    \qquad
    W_{\ell_i}
    =
    c_i\prod_{j=1}^{\ell_i-1}w_j,
    \qquad
    i=1,\ldots,m.
$$
Here the empty product for $\ell_i=1$ is understood to equal $1$, so that $W_1=c_i$.

A key feature of this topology is that every directed cycle contains the common vertex $1$.
Consequently, no two distinct cycles can occur simultaneously in a linear subdigraph, since linear subdigraphs consist of vertex-disjoint directed cycles.
Hence the only nonempty linear subdigraphs are the individual cycles listed above.

Applying Theorem~\ref{thm:coefficient_digraphs}, each cycle $C_{\ell_i}$ contributes the term $-W_{\ell_i}\lambda^{N-\ell_i}$, while the spanning cycle $C_N$ contributes the constant term $-W_N$.
All remaining coefficients vanish.
Therefore,
\begin{equation}
    p_A(\lambda)
    =
    \lambda^N
    -
    \sum_{i=1}^{m}
    W_{\ell_i}\lambda^{N-\ell_i}
    -
    W_N.
    \label{eq:common_anchor_char_poly}
\end{equation}

The polynomial in \eqref{eq:common_anchor_char_poly} has the sparse form studied in Section~\ref{sec:sparse_angular}, with intermediate exponents
$$
    q_i=N-\ell_i,
    \qquad
    i=1,\ldots,m.
$$
To apply Theorem~\ref{thm:sparse_angular}, it remains to determine whether the corresponding coefficients can be prescribed independently.

The coefficient-realization map from Definition~\ref{def:coefficient_realization_map} is
$$
    \Phi_G:
    \mathbb{R}^{N+m}
    \longrightarrow
    \mathbb{R}^{m+1},
$$
with
$$
    \Phi_G
    (w_1,\ldots,w_N,c_1,\ldots,c_m)
    =
    \left(
        -W_{\ell_1},
        \ldots,
        -W_{\ell_m},
        -W_N
    \right).
$$

We now show that $\Phi_G$ is surjective.
Let
$$
    (a_1,\ldots,a_m,b)\in\mathbb{R}^{m+1}
$$
be an arbitrary target coefficient tuple.
Choose
$$
    w_1=\cdots=w_{N-1}=1.
$$
Then
$$
    W_{\ell_i}=c_i,
    \qquad
    i=1,\ldots,m,
    \qquad
    W_N=w_N.
$$
We may therefore choose
$$
    c_i=-a_i,
    \qquad
    i=1,\ldots,m,
    \qquad
    w_N=-b.
$$
With these choices,
$$
    -W_{\ell_i}=a_i,
    \qquad
    i=1,\ldots,m,
    \qquad
    -W_N=b,
$$
and hence
$$
    \Phi_G
    (w_1,\ldots,w_N,c_1,\ldots,c_m)
    =
    (a_1,\ldots,a_m,b).
$$
Since the target tuple was arbitrary,
$$
    \Phi_G(\mathbb{R}^{N+m})
    =
    \mathbb{R}^{m+1}.
$$
Thus the coefficient-realization map is surjective.

By Theorem~\ref{thm:coefficient_realization_transfer}, the attainable spectral-angle set of $G$ is therefore
$$
    \Theta(G)
    =
    \Theta_{N;N-\ell_1,\ldots,N-\ell_m}.
$$
Define
$$
    d
    =
    \gcd
    \left(
        N-\ell_1,
        \ldots,
        N-\ell_m
    \right).
$$

Applying Theorem~\ref{thm:sparse_angular}, we obtain an exact
characterization for the common-anchor graph family,
as stated in Theorem~\ref{thm:common_anchor_chords}
and Corollary~\ref{cor:single_common_anchor_chord}.

\begin{theorem}[Common-anchor edges]
\label{thm:common_anchor_chords}
Let $G$ be obtained from the directed cycle $C_N$ by adding the directed edges
$$
    \ell_i\to1,
    \qquad
    1\le\ell_1<\cdots<\ell_m<N.
$$
Define
$$
    d
    =
    \gcd
    \left(
        N-\ell_1,
        \ldots,
        N-\ell_m
    \right).
$$
Then
$$
    \Theta(G)
    =
    (0,\pi)
    \setminus
    \left\{
        \frac{k\pi}{d}:
        1\le k<d,\;
        d\nmid Nk
    \right\}.
$$
In particular,
$$
    \boxed{
    \Theta(G)=(0,\pi)
    \quad\Longleftrightarrow\quad
    d\mid N.
    }
$$
\end{theorem}

The case of a single additional edge follows immediately by taking $m=1$.

\begin{corollary}[Single common-anchor edge]
\label{cor:single_common_anchor_chord}
Let $G$ be obtained from $C_N$ by adding the edge $\ell\to1$, where $1\le\ell<N$.
Then
$$
    \Theta(G)
    =
    (0,\pi)
    \setminus
    \left\{
        \frac{k\pi}{N-\ell}:
        1\le k<N-\ell,\;
        N-\ell\nmid Nk
    \right\}.
$$
Consequently,
$$
    \boxed{
    \Theta(G)=(0,\pi)
    \quad\Longleftrightarrow\quad
    N-\ell\mid N.
    }
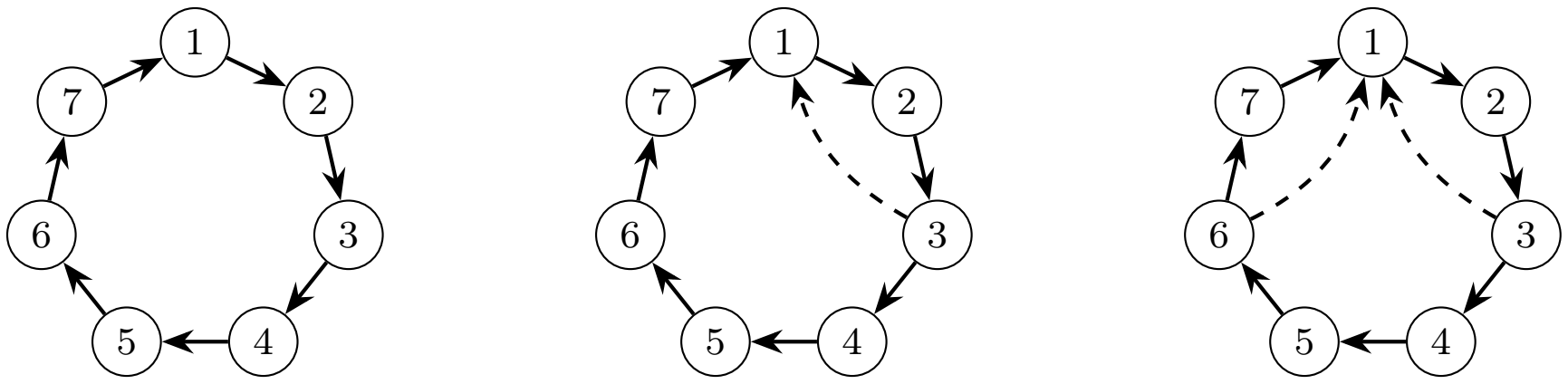
$$
\end{corollary}

\begin{figure}[htbp]
\centering
\begin{tikzpicture}[
    >=Stealth,
    vertex/.style={
        circle,
        draw,
        fill=white,
        inner sep=1.5pt,
        minimum size=5mm,
        font=\scriptsize
    },
    cycleedge/.style={->, thick},
    feedback/.style={->, thick, dashed}
]

\foreach \panel/\shift in {1/0,2/4.3,3/8.6} {
    \begin{scope}[xshift=\shift cm]
        \foreach \i in {1,...,7} {
            \pgfmathsetmacro{\angle}{90-360*(\i-1)/7}
            \node[vertex] (v\panel-\i)
                at (\angle:1.15cm) {\i};
        }

        \foreach \i in {1,...,6} {
            \pgfmathtruncatemacro{\j}{\i+1}
            \draw[cycleedge]
                (v\panel-\i) -- (v\panel-\j);
        }

        \draw[cycleedge]
            (v\panel-7) -- (v\panel-1);
    \end{scope}
}

\draw[feedback, bend left=22]
    (v2-3) to (v2-1);

\draw[feedback, bend left=22]
    (v3-3) to (v3-1);

\draw[feedback, bend right=25]
    (v3-6) to (v3-1);

\node[align=center, font=\small]
    at (0,-1.8)
    {(a) Directed cycle $C_7$};

\node[align=center, font=\small]
    at (4.3,-1.8)
    {(b) $C_7+\{3\to1\}$};

\node[align=center, font=\small]
    at (8.6,-1.8)
    {(c) $C_7+\{3\to1,6\to1\}$};

\node[align=center, font=\scriptsize]
    at (0,-2.35)
    {$\displaystyle
      \Theta(C_7)=
      \left\{\frac{k\pi}{7}:k=1,\ldots,6\right\}$};

\node[align=center, font=\scriptsize]
    at (4.3,-2.35)
    {$\displaystyle
      \Theta(G_1)=
      (0,\pi)\setminus
      \left\{\frac{\pi}{4},\frac{\pi}{2},\frac{3\pi}{4}\right\}$};

\node[align=center, font=\scriptsize]
    at (8.6,-2.35)
    {$\displaystyle
      \Theta(G_2)=(0,\pi)$};

\end{tikzpicture}

\caption{Effect of additional feedback edges on spectral-angle
realizability. (a) Directed cycle $C_7$;
(b) addition of the edge $3\to1$;
(c) further addition of the edge $6\to1$.
Solid arrows denote cycle edges, and dashed arrows denote
additional feedback edges.}
\label{fig:feedback_angle_transition}
\end{figure}

Figure~\ref{fig:feedback_angle_transition} illustrates the effect of additional feedback edges on spectral-angle realizability. The directed cycle $C_7$ admits only the six angles given by Proposition~\ref{prop:directed_cycle}.
Adding the edge $3\to1$ introduces a cycle-length deficit of $4$, and Corollary~\ref{cor:single_common_anchor_chord} gives the corresponding attainable-angle set.
Adding the edge $6\to1$ introduces a second deficit of $1$. Since $\gcd(4,1)=1$, Theorem~\ref{thm:common_anchor_chords} guarantees full spectral-angle realizability.

\begin{remark}[Full spectral-angle realizability without spectral arbitrariness]
\label{rem:full_angles_not_spectral_arbitrariness}
Consider the common-anchor construction with $\ell=N-1$ and $N\ge3$.
Since $N-\ell=1$, Corollary~\ref{cor:single_common_anchor_chord} gives
$$
    \Theta(G)=(0,\pi).
$$
However, the realizable characteristic polynomials have the restricted form
$$
    p_A(\lambda)=\lambda^N+a\lambda+b,
    \qquad a,b\in\mathbb{R},
$$
and therefore cannot represent every monic real polynomial of degree $N$.
Thus, full spectral-angle realizability does not imply spectral arbitrariness.
\end{remark}

\subsection{Directed Bouquets of Cycles}
\label{sec:directed_bouquets}

We next consider directed bouquets of cycles, illustrated in Figure~\ref{fig:directed_bouquet}, in which several directed cycles share a common vertex and are otherwise vertex-disjoint.
We also permit a self-loop at the common vertex, which is regarded as a directed cycle of length one.

Let $G$ consist of $m\ge2$ directed cycles $C_1,\ldots,C_m$, with respective lengths $\ell_1,\ldots,\ell_m\ge1$ and maximum length $\ell_{\max}\ge2$.
Suppose that all cycles share exactly one common vertex $v$ and are otherwise vertex-disjoint, so that
$$
    V(C_i)\cap V(C_j)=\{v\},
    \qquad i\neq j.
$$
In particular, a cycle of length one is a self-loop at $v$.
Since each cycle contributes $\ell_i-1$ vertices in addition to the common vertex, the total number of vertices is
$$
N
=
1+\sum_{i=1}^{m}(\ell_i-1).
$$

For each cycle $C_i$, denote its cycle product by
$$
W_i
=
\prod_{e\in C_i}w_e,
\qquad
i=1,\ldots,m.
$$

Every directed cycle in the bouquet contains the common vertex $v$.
Consequently, no two distinct cycles can occur simultaneously in a linear subdigraph, since linear subdigraphs consist of vertex-disjoint directed cycles.
Hence the only nonempty linear subdigraphs are the individual cycles $C_1,\ldots,C_m$.

For each $j=1,\ldots,N$, the set $\mathcal{L}_j$ consists precisely of the cycles $C_i$ having length $j$,
$$
\mathcal{L}_j
=
\{C_i:\ell_i=j\}.
$$
Since every $L\in\mathcal{L}_j$ consists of a single directed cycle, $n(L)=1$.
Hence, by Theorem~\ref{thm:coefficient_digraphs},
$$
a_j
=
\sum_{L\in\mathcal{L}_j}
(-1)^{n(L)}\Pi(L)
=
-\sum_{L\in\mathcal{L}_j}\Pi(L).
$$
Thus, if several cycles have the same length, their cycle products are summed in the same coefficient.

Let $r$ denote the number of distinct cycle lengths occurring in the bouquet, and let
$$
s_1<\cdots<s_r=\ell_{\max}
$$
denote these distinct lengths.
Define
$$
S_j
=
\sum_{L\in\mathcal{L}_{s_j}}\Pi(L)
=
\sum_{i:\,\ell_i=s_j}W_i,
\qquad
j=1,\ldots,r.
$$
Then the characteristic polynomial is
$$
p_A(\lambda)
=
\lambda^N
-
\sum_{j=1}^{r}
S_j\lambda^{N-s_j}.
$$

Since $\ell_{\max}\le N$, we may factor out the common power $\lambda^{N-\ell_{\max}}$ to obtain
$$
p_A(\lambda)
=
\lambda^{N-\ell_{\max}}
\left(
    \lambda^{\ell_{\max}}
    -
    \sum_{j=1}^{r-1}
    S_j\lambda^{\ell_{\max}-s_j}
    -
    S_r
\right).
$$
If $N>\ell_{\max}$, the factor $\lambda^{N-\ell_{\max}}$ contributes only the eigenvalue $0$, which has no spectral angle.
If $N=\ell_{\max}$, this factor equals $1$.
In either case, the attainable spectral angles are determined entirely by the reduced polynomial
$$
q_A(\lambda)
=
\lambda^{\ell_{\max}}
-
\sum_{j=1}^{r-1}
S_j\lambda^{\ell_{\max}-s_j}
-
S_r.
$$

It remains to determine whether the coefficients $S_1,\ldots,S_r$ can be prescribed independently.
Because the cycles share only the vertex $v$, their edge sets are pairwise disjoint, and hence the cycle products $W_1,\ldots,W_m$ can be varied independently.
For any prescribed values $a_1,\ldots,a_r\in\mathbb{R}$, choose one cycle $C_{i_j}$ of each distinct length $s_j$.
On $C_{i_j}$, set all but one edge weight equal to $1$ and choose the remaining edge weight so that $W_{i_j}=a_j$.
For every other cycle of the same length, set at least one edge weight equal to $0$.
Then
$$
S_j=a_j,
\qquad
j=1,\ldots,r.
$$
This construction also applies to a self-loop, whose cycle product is simply its edge weight.
Thus $S_1,\ldots,S_r$ can be prescribed independently over $\mathbb{R}$.

Consequently, the reduced polynomial realizes every choice of its displayed coefficients.
Applying Theorem~\ref{thm:sparse_angular}, we prove the following exact characterization of the attainable spectral-angle set for directed bouquets of cycles.

\begin{theorem}[Directed bouquets of cycles]
\label{thm:directed_bouquets}
Let $G$ consist of $m\ge2$ directed cycles sharing exactly one common vertex and otherwise vertex-disjoint, where cycles of length one are permitted and $\ell_{\max}\ge2$.
Let $r$ denote the number of distinct cycle lengths occurring in $G$, and let
$
s_1<\cdots<s_r=\ell_{\max}
$
denote these distinct lengths.

If $r=1$, then
$$
\Theta(G)
=
\left\{
    \frac{k\pi}{\ell_{\max}}:
    k=1,\ldots,\ell_{\max}-1
\right\}.
$$

If $r\ge2$, define
$$
d
=
\gcd
\left(
    \ell_{\max}-s_1,
    \ldots,
    \ell_{\max}-s_{r-1}
\right).
$$
Then
$$
\Theta(G)
=
(0,\pi)
\setminus
\left\{
    \frac{k\pi}{d}:
    1\le k<d,\;
    d\nmid \ell_{\max}k
\right\}.
$$
Consequently,
$$
\boxed{
\Theta(G)=(0,\pi)
\quad\Longleftrightarrow\quad
d\mid \ell_{\max}.
}
$$
\end{theorem}

\begin{proof}
If $r=1$, the reduced polynomial has the form
$$
q_A(\lambda)
=
\lambda^{\ell_{\max}}-S_1,
$$
where $S_1$ ranges over $\mathbb{R}$.
The assertion therefore follows from Proposition~\ref{prop:directed_cycle}.

Suppose now that $r\ge2$.
The reduced polynomial has the sparse form
$$
q_A(\lambda)
=
\lambda^{\ell_{\max}}
+
\sum_{j=1}^{r-1}
a_j\lambda^{\ell_{\max}-s_j}
+
b,
\qquad
a_1,\ldots,a_{r-1},b\in\mathbb{R},
$$
where the coefficients can be prescribed independently.
The intermediate exponents are
$$
q_j=\ell_{\max}-s_j,
\qquad
j=1,\ldots,r-1.
$$
By Theorem~\ref{thm:sparse_angular}, the attainable spectral-angle set is
$$
\Theta(G)
=
(0,\pi)
\setminus
\left\{
    \frac{k\pi}{d}:
    1\le k<d,\;
    d\nmid \ell_{\max}k
\right\}.
$$
The same theorem gives
$$
\Theta(G)=(0,\pi)
\quad\Longleftrightarrow\quad
d\mid\ell_{\max}.
$$
\end{proof}

The attainable spectral-angle set of a directed bouquet therefore depends only on the distinct cycle lengths occurring in the graph.
Indeed, cycles of the same length contribute to a single coefficient that can still be prescribed arbitrarily, so their multiplicities do not affect $\Theta(G)$.
Moreover, the total number of vertices $N$ does not enter the final angular characterization, since the factor $\lambda^{N-\ell_{\max}}$ contributes only zero eigenvalues when $N>\ell_{\max}$ and equals $1$ otherwise.

\begin{figure}[htbp]
\centering
\begin{tikzpicture}[
    >=Stealth,
    vertex/.style={
        circle, draw, minimum size=6mm,
        inner sep=0pt, fill=white
    },
    cycle/.style={
        <-, thick, dashed, >={Stealth}
    },
    every node/.style={font=\small}
]

\begin{scope}[xshift=0cm, scale=0.65,
              every node/.append style={transform shape}]

    \node[vertex] (v1) at (0,0) {$v$};

    \draw[cycle]
        (v1.135)
        .. controls (-0.65,1.9) and (-2.2,2.1) ..
        (-2.2,1.0)
        .. controls (-2.2,0.15) and (-0.65,0.35) ..
        (v1.135);
    \node at (-1.35,1.05) {$C_4$};

    \draw[cycle]
        (v1.45)
        .. controls (0.65,0.35) and (2.2,0.15) ..
        (2.2,1.0)
        .. controls (2.2,2.1) and (0.65,1.9) ..
        (v1.45);
    \node at (1.35,1.05) {$C_{10}$};

    \node[vertex] at (0,0) {$v$};

\end{scope}

\begin{scope}[xshift=4.5cm, scale=0.65,
              every node/.append style={transform shape}]

    \node[vertex] (v2) at (0,0) {$v$};

    \draw[cycle]
        (v2.135)
        .. controls (-0.65,1.9) and (-2.2,2.1) ..
        (-2.2,1.0)
        .. controls (-2.2,0.15) and (-0.65,0.35) ..
        (v2.135);
    \node at (-1.35,1.05) {$C_4$};

    \draw[cycle]
        (v2.45)
        .. controls (0.65,0.35) and (2.2,0.15) ..
        (2.2,1.0)
        .. controls (2.2,2.1) and (0.65,1.9) ..
        (v2.45);
    \node at (1.35,1.05) {$C_{10}$};

    \draw[cycle]
        (v2.225)
        .. controls (-0.65,-0.35) and (-2.2,-0.15) ..
        (-2.2,-1.0)
        .. controls (-2.2,-2.1) and (-0.65,-1.9) ..
        (v2.225);
    \node at (-1.35,-1.05) {$C_7$};

    \node[vertex] at (0,0) {$v$};

\end{scope}

\begin{scope}[xshift=9cm, scale=0.65,
              every node/.append style={transform shape}]

    \node[vertex] (v3) at (0,0) {$v$};

    \draw[cycle]
        (v3.135)
        .. controls (-0.65,1.9) and (-2.2,2.1) ..
        (-2.2,1.0)
        .. controls (-2.2,0.15) and (-0.65,0.35) ..
        (v3.135);
    \node at (-1.35,1.05) {$C_4$};

    \draw[cycle]
        (v3.45)
        .. controls (0.65,0.35) and (2.2,0.15) ..
        (2.2,1.0)
        .. controls (2.2,2.1) and (0.65,1.9) ..
        (v3.45);
    \node at (1.35,1.05) {$C_{10}$};

    \draw[cycle]
        (v3.225)
        .. controls (-0.65,-0.35) and (-2.2,-0.15) ..
        (-2.2,-1.0)
        .. controls (-2.2,-2.1) and (-0.65,-1.9) ..
        (v3.225);
    \node at (-1.35,-1.05) {$C_7$};

    \draw[cycle]
        (v3.315)
        .. controls (0.65,-1.9) and (2.2,-2.1) ..
        (2.2,-1.0)
        .. controls (2.2,-0.15) and (0.65,-0.35) ..
        (v3.315);
    \node at (1.35,-1.05) {$C_9$};

    \node[vertex] at (0,0) {$v$};

\end{scope}


\node[align=center, font=\small]
    at (0,-1.85)
    {(a) Lengths $4,10$};

\node[align=center, font=\small]
    at (4.5,-1.85)
    {(b) Lengths $4,7,10$};

\node[align=center, font=\small]
    at (9,-1.85)
    {(c) Lengths $4,7,9,10$};


\node[align=center, font=\scriptsize]
    at (0,-2.65)
    {$\displaystyle \Theta(G_1)=(0,\pi)\setminus$\\[2pt]
     $\displaystyle
     \left\{
     \frac{\pi}{6},\frac{\pi}{3},
     \frac{2\pi}{3},\frac{5\pi}{6}
     \right\}$};

\node[align=center, font=\scriptsize]
    at (4.5,-2.65)
    {$\displaystyle \Theta(G_2)=(0,\pi)\setminus$\\[2pt]
     $\displaystyle
     \left\{
     \frac{\pi}{3},\frac{2\pi}{3}
     \right\}$};

\node[align=center, font=\scriptsize]
    at (9,-2.65)
    {$\displaystyle \Theta(G_3)=(0,\pi)$};

\end{tikzpicture}

\caption{Effect of additional cycle lengths on spectral-angle
realizability in directed bouquets.
Each panel shows directed cycles sharing a common vertex $v$.
The dashed curves represent directed cycles schematically,
with their lengths indicated by the labels.}
\label{fig:bouquet_angle_transition}
\end{figure}

Figure~\ref{fig:bouquet_angle_transition} illustrates the dependence of spectral-angle realizability on the distinct cycle lengths of a directed bouquet. 
Starting with cycle lengths $4$ and $10$, the relevant deficit is $6$. Adding a cycle of length $7$ changes the gcd to $\gcd(6,3)=3$, while adding a further cycle of length $9$ reduces it to $\gcd(6,3,1)=1$.
The attainable-angle sets displayed in the figure follow directly from Theorem~\ref{thm:directed_bouquets}. 
In particular, the final bouquet admits every angle in $(0,\pi)$.

\subsection{Arithmetic and Extremal Consequences}
\label{sec:exact_extremal_consequences}

The common-anchor and bouquet families admit a unified description in terms of cycle-length deficits.
For the common-anchor family, set
$$
    t=N,
    \qquad
    \delta_i=N-\ell_i,
$$
while for a directed bouquet with at least two distinct cycle lengths, set
$$
    t=\ell_{\max},
    \qquad
    \delta_j=\ell_{\max}-s_j,
    \qquad
    j=1,\ldots,r-1.
$$
In both cases, the distinct deficits, arranged in increasing order, satisfy
$$
    1\le\delta_1<\cdots<\delta_m\le t-1,
$$
where $m$ denotes their number.
The upper bound $t-1$ corresponds to a self-loop at the common vertex.
For the purposes of the following proposition, we also include the zero-deficit cases: the underlying directed cycle in the common-anchor construction and bouquets whose cycles all have length $t$.
We now determine how many distinct deficits guarantee full spectral-angle realizability, independently of their values.

\begin{proposition}[Sharp deficit threshold]
\label{prop:sharp_deficit_threshold}
Let $t\ge2$, and define
$$
    \nu(t)
    =
    \min
    \left\{
        q\in\mathbb{N}:
        q\nmid t
    \right\}.
$$
For either the common-anchor or bouquet family, including the zero-deficit cases, let $m\ge0$ denote the number of distinct cycle deficits.
If
$$
    m
    >
    \left\lfloor
        \frac{t-1}{\nu(t)}
    \right\rfloor,
$$
then
$$
    \Theta(G)=(0,\pi).
$$
The bound is sharp for every $t\ge2$.
\end{proposition}

\begin{proof}

Let $m\ge1$, and set
$$
    d=\gcd(\delta_1,\ldots,\delta_m).
$$
By Theorems~\ref{thm:common_anchor_chords} and~\ref{thm:directed_bouquets},
$$
    \Theta(G)=(0,\pi)
    \quad\Longleftrightarrow\quad
    d\mid t.
$$
If full spectral-angle realizability fails, then $d\nmid t$, and hence $d\ge\nu(t)$.

Since $d$ divides every deficit, we can write
$$
    \delta_i=k_i d,
    \qquad
    k_i\in\mathbb{N}.
$$
The integers $k_i$ are distinct because the deficits $\delta_i$ are distinct.
Since $\delta_i\le t-1$, we obtain
$$
    1\le k_i\le
    \left\lfloor
        \frac{t-1}{d}
    \right\rfloor.
$$
Thus
$$
    \{k_1,\ldots,k_m\}
    \subseteq
    \left\{
        1,2,\ldots,
        \left\lfloor
            \frac{t-1}{d}
        \right\rfloor
    \right\}.
$$
Taking cardinalities gives
$$
    m
    =
    \left|\{k_1,\ldots,k_m\}\right|
    \le
    \left\lfloor
        \frac{t-1}{d}
    \right\rfloor
    \le
    \left\lfloor
        \frac{t-1}{\nu(t)}
    \right\rfloor.
$$
Therefore, full spectral-angle realizability can fail only when
$$
    m
    \le
    \left\lfloor
        \frac{t-1}{\nu(t)}
    \right\rfloor.
$$
Equivalently, whenever
$$
    m
    >
    \left\lfloor
        \frac{t-1}{\nu(t)}
    \right\rfloor,
$$
we have $\Theta(G)=(0,\pi)$.

To prove sharpness, set
$$
    q
    =
    \left\lfloor
        \frac{t-1}{\nu(t)}
    \right\rfloor.
$$
Suppose first that $t\ge3$, so that $q\ge1$.
We choose multiples of $\nu(t)$ so that their greatest common divisor does not divide $t$, while taking as many distinct deficits as possible.
Specifically, choose
$$
    \delta_j=j\nu(t),
    \qquad
    j=1,\ldots,q.
$$
By the definition of $q$, these are precisely the positive multiples of $\nu(t)$ not exceeding $t-1$, and hence correspond to valid shorter cycle lengths in both families.
Moreover,
$$
    \gcd(\delta_1,\ldots,\delta_q)
    =
    \nu(t)
    \nmid t.
$$
By Theorems~\ref{thm:common_anchor_chords} and~\ref{thm:directed_bouquets}, full spectral-angle realizability therefore fails with exactly $m=q$ distinct deficits.
Since failure is possible at $m=q$, the sufficient condition $m>q$ cannot be weakened to $m>q-1$, making the bound sharp.

Finally, if $t=2$, then $q=0$.
The directed cycle $C_2$ and a bouquet consisting of two directed cycles of length two have no deficits and fail full spectral-angle realizability.
Thus the condition $m>0$ cannot be weakened to $m>-1$.
Therefore, the bound is sharp for every $t\ge2$.

\end{proof}

Thus, sufficiently many distinct shorter cycle lengths force full spectral-angle realizability, independently of their particular values.
The same sharp threshold applies to both structured graph families, including the possibility of self-loops.

\section{Sufficient Conditions for General Directed Graphs}
\label{sec:general_sufficient_conditions}\label{sec:5}

We now use the exact results of Section~\ref{sec:exact} to derive sufficient conditions for more general directed graphs.
The key idea is to combine the attainable-angle sets of suitable subgraphs, without characterizing all cycles or the coefficient-realization map of the full graph.

\subsection{Subgraph Decomposition Criterion}
\label{sec:subgraph_decomposition}

\begin{proposition}[Subgraph decomposition criterion]
\label{prop:subgraph_decomposition}
Let $G$ be a directed graph containing subgraphs $H_1,\ldots,H_s$ such that
$$
    \Theta(H_j)=(0,\pi)\setminus E_j,
    \qquad 1\le j\le s.
$$
Then
$$
    (0,\pi)\setminus\bigcap_{j=1}^{s}E_j
    \subseteq
    \Theta(G).
$$
In particular,
$$
    \bigcap_{j=1}^{s}E_j=\varnothing
    \quad\Longrightarrow\quad
    \Theta(G)=(0,\pi).
$$
\end{proposition}

\begin{proof}
Let $\theta\in(0,\pi)$ satisfy
$$
    \theta\notin\bigcap_{j=1}^{s}E_j.
$$
Then $\theta\notin E_j$ for at least one $j$, and hence
$$
    \theta\in\Theta(H_j)\subseteq\Theta(G),
$$
where the inclusion follows from Proposition~\ref{prop:monotonicity}.
This proves the asserted inclusion, which yields full realizability when the intersection is empty.
\end{proof}

The subgraphs need not be edge-disjoint or cover all edges of $G$.
They may also belong to different families characterized in Section~\ref{sec:exact}.
Cycles involving edges from several subgraphs may yield further attainable angles, so the inclusion need not be an equality.

\subsection{Cycle-Deficit Criterion}
\label{sec:cycle_deficit_criterion}

Suppose that $G$ contains a spanning directed cycle
$$
    C_N:
    \qquad
    1\to2\to\cdots\to N\to1,
$$
and additional directed edges $e_1,\ldots,e_m$, where $m\ge1$ and self-loops are permitted.
Each edge $e_i$ closes a directed path in $C_N$, forming a cycle of length $\ell_i<N$.
Set
$$
    H_i=C_N\cup\{e_i\},
    \qquad
    \delta_i=N-\ell_i.
$$
After a cyclic relabelling, Corollary~\ref{cor:single_common_anchor_chord} gives
$$
    \Theta(H_i)=(0,\pi)\setminus E_i,
$$
where
$$
    E_i=
    \left\{
        \frac{k\pi}{\delta_i}:
        1\le k<\delta_i,\;
        \delta_i\nmid Nk
    \right\}.
$$

Let $d=\gcd(\delta_1,\ldots,\delta_m)$.
By Corollary~\ref{cor:single_common_anchor_chord}, the exceptional set for $H_i$ is
$$
    E_i=
    \left\{
        \frac{k\pi}{\delta_i}:
        1\le k<\delta_i,\;
        \delta_i\nmid Nk
    \right\}.
$$

Equivalently, as in the proof of Theorem~\ref{thm:sparse_angular}, an angle belongs to every exceptional set $E_i$ if and only if
$$
    \sin(\delta_i\theta)=0
    \quad\text{for all }i,
    \qquad
    \sin(N\theta)\neq0.
$$
By the B\'ezout argument in the proof of Theorem~\ref{thm:sparse_angular}, the first condition is equivalent to
$$
    \theta=\frac{k\pi}{d},
    \qquad 1\le k<d.
$$
At these angles, $\sin(N\theta)\neq0$ is equivalent to $d\nmid Nk$.
Hence
$$
    \bigcap_{i=1}^{m}E_i
    =
    \left\{
        \frac{k\pi}{d}:
        1\le k<d,\;
        d\nmid Nk
    \right\}.
$$

\begin{proposition}[Cycle-deficit lower bound]
\label{prop:cycle_deficit_criterion}
Let $G$ contain a spanning directed cycle $C_N$ and $m\ge1$ additional directed edges, with self-loops permitted.
Let $\ell_i<N$ be the length of the cycle formed by the $i$th edge together with $C_N$, and define
$$
    d=\gcd(N-\ell_1,\ldots,N-\ell_m).
$$
Then
$$
    (0,\pi)\setminus
    \left\{
        \frac{k\pi}{d}:
        1\le k<d,\;
        d\nmid Nk
    \right\}
    \subseteq
    \Theta(G).
$$
In particular,
$$
    d\mid N
    \quad\Longrightarrow\quad
    \Theta(G)=(0,\pi).
$$
\end{proposition}

The criterion uses only cycles formed by $C_N$ and a single additional edge.
Cycles involving multiple additional edges may yield further attainable angles, so the condition is sufficient but not necessary.
In particular, coprime deficits guarantee full realizability.
The counting argument of Proposition~\ref{prop:sharp_deficit_threshold} also shows that full realizability is guaranteed whenever the number $r$ of distinct deficits satisfies
$$
    r>
    \left\lfloor
        \frac{N-1}{\nu(N)}
    \right\rfloor.
$$

\subsection{Worst-Case Edge-Count Guarantee}
\label{sec:edge_count_guarantee}

We finally derive a sufficient condition for full spectral-angle realizability that depends only on the number of additional edges.
For a directed graph on $N$ vertices containing a spanning directed cycle $C_N$, each edge outside $C_N$ creates a shorter directed cycle of length $1\le\ell\le N-1$, with deficit
$$
    \delta=N-\ell\in\{1,\ldots,N-1\}.
$$
For each fixed deficit, there are exactly $N$ possible additional directed edges, including self-loops when $\delta=N-1$.

\begin{proposition}[Worst-case edge-count guarantee]
\label{prop:edge_count_guarantee}
Let $G$ be a directed graph on $N\ge2$ vertices containing a spanning directed cycle $C_N$, with self-loops permitted.
If
$$
    |E(G)\setminus E(C_N)|
    >
    N\left\lfloor\frac{N-1}{\nu(N)}\right\rfloor,
$$
then
$$
    \Theta(G)=(0,\pi).
$$
\end{proposition}

\begin{proof}
Suppose that $\Theta(G)\neq(0,\pi)$.
If $G$ has no additional edges, then
$$
    |E(G)\setminus E(C_N)|=0,
$$
and the required upper bound holds.

Otherwise, let $d$ be the greatest common divisor of the deficits of all additional edges.
By Proposition~\ref{prop:cycle_deficit_criterion}, $d\mid N$ implies $\Theta(G)=(0,\pi)$.
Its contrapositive therefore gives $d\nmid N$, and hence $d\ge\nu(N)$.

Since every deficit is a positive multiple of $d$ and is at most $N-1$, the number of distinct deficit classes is at most
$$
    \left\lfloor\frac{N-1}{d}\right\rfloor
    \le
    \left\lfloor\frac{N-1}{\nu(N)}\right\rfloor.
$$
Each deficit class contains at most $N$ additional edges, so
$$
    |E(G)\setminus E(C_N)|
    \le
    N\left\lfloor\frac{N-1}{\nu(N)}\right\rfloor.
$$
Thus, failure of full spectral-angle realizability implies this edge-count bound.
\end{proof}

This is a placement-independent sufficient guarantee rather than an exact edge-count threshold, since additional cycle interactions may yield full realizability with fewer edges.

\section{Conclusion and Outlook}\label{sec:6}

We have investigated the spectral angles attainable by real matrices with a prescribed directed graph topology.
The analysis separates two sources of spectral restrictions: the exponent support of the characteristic polynomial, determined by directed-cycle structure, and the dependence of its coefficients on admissible edge weights.
This separation provides a route from an exact polynomial-level characterization to graph-specific realization results.

For sparse real polynomials with freely varying coefficients, we obtained an exact description of the attainable root arguments in terms of the greatest common divisor of the intermediate exponents.
The excluded angles form a finite arithmetic set, and full angular realizability is characterized by a divisibility condition.
At the graph level, a coefficient-realization map identifies when this polynomial characterization can be transferred without loss.
This yields exact results for directed cycles, common-anchor edge constructions, and directed bouquets of cycles, together with arithmetic bounds on the number of distinct cycle deficits required for full realizability.
For more general graphs containing a spanning directed cycle, monotonicity under edge addition leads to cycle-deficit and edge-count sufficient conditions.
These results provide guarantees without requiring an explicit characterization of all characteristic-polynomial coefficients of the larger graph.

The results may also be relevant to the analysis of oscillatory modes in topology-constrained dynamical systems. Potential applications include recurrent neural networks and structured state-space models \cite{Jaeger2001,GuDao2024,DaoGu2024}, where the spectral properties of state-transition matrices influence temporal dynamics, as well as power systems \cite{Kundur2004} and networked control and mechanical systems \cite{Bamieh2012}, where oscillatory behavior is closely related to the underlying system dynamics. In such settings, the characterization of attainable spectral angles may help identify which spectral directions are permitted or excluded by a prescribed interaction topology. However, practical applications typically impose additional constraints, including stability, sign restrictions, and bounds on interaction strengths. Incorporating these constraints could establish a closer connection between spectral-angle realizability and the analysis and design of physically constrained dynamical systems.

A principal open direction concerns coefficient realizability for less restricted graph topologies.
In general, the characteristic-polynomial coefficients are polynomial functions of edge weights and need not vary independently.
The coefficient-realization map may therefore have a proper, nonlinear image, preventing direct application of the free-coefficient characterization.
It would be useful to identify graph-theoretic conditions guaranteeing surjectivity, as well as weaker conditions sufficient to determine attainable spectral angles.
More generally, characterizing angular realizability directly from constrained coefficient images could extend the framework beyond the structured families considered here.

Another direction is to investigate simultaneous spectral-angle realization.
The condition $\Theta(G)=(0,\pi)$ allows the realizing matrix to depend on the prescribed angle and therefore does not require multiple target angles to occur in one spectrum.
Determining which collections of angles can be realized simultaneously would lead to a stronger realization problem.
Related questions arise when additional restrictions are imposed on eigenvalue moduli or on other parts of the spectrum.
These extensions would connect the present angular formulation more closely with structured inverse eigenvalue problems.

Finally, the results rely on the convention that permitted edge weights may vanish.
This assumption gives the inclusion of compatible matrix families under edge addition and is essential to the subgraph arguments used in Section~\ref{sec:5}.
Requiring every prescribed edge to have nonzero weight leads to an exact-support problem for which the same monotonicity argument is not immediately available.
Determining whether the angular characterizations and sufficient conditions can be extended to exact-support families, or to families with additional sign or magnitude restrictions, remains an interesting question.

The results thus identify a tractable arithmetic mechanism governing spectral-angle realizability in several directed graph families, while highlighting coefficient dependence as a central obstacle to extending exact characterizations to general topologies.

\section*{Acknowledgments}
This research has received funding from the European Union’s Horizon Europe Research and Innovation Programme under grant agreement No. 101157369.


\bibliographystyle{elsarticle-num}
\bibliography{bib}

\end{document}